\documentclass[11pt]{article}
\usepackage{latexsym,amsmath,amssymb,mathrsfs,graphicx,hyperref,mathpazo,soul,color,amsthm}
\hypersetup{pdftex,colorlinks=true,linkcolor=blue,citecolor=blue,filecolor=blue,urlcolor=blue}

\usepackage{url}
\usepackage{xcolor}

\usepackage{soul}
\usepackage{etoolbox,xurl}

\hypersetup{pdftitle={Cubic Diophantine equations: integer solutions beyond direct search},
  pdfauthor={Bogdan Grechuk}}
\makeatletter
\AtBeginEnvironment{thebibliography}{%
  \let\revision@bibitem\@bibitem
  \def\@bibitem#1{\normalfont\unboldmath\revision@bibitem{#1}%
    \ifboolexpr{test {\ifstrequal{#1}{BremnerMacleodCorr2025}} or
      test {\ifstrequal{#1}{GrechukAgbanwa2026}} or
      test {\ifstrequal{#1}{MR1484478a}}}
      {\bfseries\boldmath}{}%
  }}
\makeatother

\renewcommand{\le}{\leqslant}
\def\tr{{\raise0pt\hbox{$\scriptscriptstyle\top$}}}

\def\eop{\hfill{$\Box$}\medskip}
\newtheorem{theorem}{Theorem}[section]
\newtheorem{exercise}[theorem]{Exercise}
\newtheorem{proposition}[theorem]{Proposition}
\newtheorem{example}[theorem]{Example}
\newenvironment{detail}{\noindent\emph{Detail}.}{\phantom{a}\eop} 
\newtheorem{problem}[theorem]{Problem}

\title{\vspace{-1.5 cm}{\bf Cubic Diophantine equations: integer solutions beyond direct search}}

\author{Bogdan Grechuk\footnote{School of Computing and Mathematical Sciences, University of Leicester, LE1 7RH, UK; bg83@leicester.ac.uk}
}

\newif\ifshowcorrections
\showcorrectionstrue

\begin{document}
	
	\maketitle
	
	\begin{abstract}
		Hilbert's tenth problem for cubic equations asks whether there exists an algorithm that determines whether a cubic equation with integer coefficients has any integer solutions. This question remains open even for cubic equations in three variables. One major difficulty is the existence of equations in this class that are solvable in integers, but whose solutions are so enormous that no direct search can feasibly uncover them. We survey some elementary methods for finding such large integer solutions and apply these methods to resolve several open questions. 
	\end{abstract}
	
	
	
	\section{Introduction.}
	
	The tenth problem from Hilbert's famous list of open problems for the 20th century \cite{MR1557926} asked for an algorithm that, given a polynomial equation with integer coefficients,
	\[
	P(x_1, x_2, \dots, x_n) = 0,
	\]
	decides whether it has any integer solutions. In 1970, Matiyasevich \cite{MR258744}, building on earlier work of Davis, Putnam, and Robinson \cite{MR133227}, proved that no such algorithm exists. Moreover, it is known \cite{MR578379} that the problem remains undecidable (at least when restricted to positive integer solutions) even for equations of degree $4$. On the other hand, there is an algorithm for solving this problem for all linear and quadratic equations \cite{MR2055712}. This leaves open the cubic case. It is known \cite{MR4731077} that the problem is solvable for cubic equations in at most two variables, but the three-variable case remains unresolved.
	
	\begin{problem}\label{prob:3varcub}
		Given a cubic polynomial $P(x,y,z)$ with integer coefficients, determine whether the equation	 
		\begin{equation}\label{eq:3var}
			P(x,y,z) = 0
		\end{equation}
		has any integer solution.
	\end{problem}
	
	
	If $S(P)$ is the set of all integer solutions to \eqref{eq:3var}, Problem \ref{prob:3varcub} asks the most basic question about this set: whether it is empty or non-empty. If $S(P)$ is non-empty, there are many further natural questions one may ask: for example, whether $S(P)$ contains triples of positive integers, or whether $S(P)$ is finite or infinite.
	
	\begin{problem}\label{prob:3varcubpos}
		Given a cubic polynomial $P(x,y,z)$ with integer coefficients, determine whether equation \eqref{eq:3var} has any solution in \emph{positive} integers.
	\end{problem}
	
	\begin{problem}\label{prob:3varcubinf}
		Given a cubic polynomial $P(x,y,z)$ with integer coefficients, determine whether equation \eqref{eq:3var} has finitely or infinitely many integer solutions.
	\end{problem}
	
	While we discuss Problems \ref{prob:3varcub} - \ref{prob:3varcubinf} in this work, our main focus will be Problem \ref{prob:3varcub}, which is exactly the cubic three-variable case of Hilbert's original formulation. This problem is extremely difficult in general, so we study it for individual equations. In \cite[Section~8.3]{MR4823864}, the following approach is proposed: order equations by a parameter called \emph{length}, attempt to solve the problem for individual equations in that order, and investigate how far this method can be pushed. The length of a polynomial $P$ consisting of $k$ non-similar monomials of degrees $d_1, \dots, d_k$ with non-zero integer coefficients $a_1, \dots, a_k$ is defined as
	\begin{equation}\label{eq:ldef}
		l(P) = \sum_{i=1}^k \log_2(|a_i|) + \sum_{i=1}^k d_i = \log_2 L(P), 
		\quad \text{where} \quad L(P) = \prod_{i=1}^k \bigl(|a_i|\cdot 2^{d_i}\bigr).
	\end{equation}
	The shortest cubic equations in exactly three variables are\footnote{There are also variants such as $-xyz=0$ or $xyz-1=0$. We regard two equations as equivalent if they can be transformed into each other by renaming or permuting the variables, changing the signs of the variables (except for Problem \ref{prob:3varcubpos}), or multiplying the whole equation by $-1$. From now on, we present only one representative from each equivalence class.} 
	$xyz=0$ and $xyz+1=0$, both of length $l=3$. These equations clearly have integer solutions. The shortest three-variable cubic equation with no integer solutions is $2xyz+1=0$, which has length $l=4$. This equation has no solutions modulo $2$. 
	The shortest three-variable cubic equation that has solutions modulo every integer but no integer solutions is
	$
	x^2 y + y^2 + z^2 + 1 = 0,
	$
	which has length $l=7$.
	
	In fact, the answer to Problem \ref{prob:3varcub} can often be confidently guessed even before it is solved. For some equations, like, for example, 
	\begin{equation}\label{eq:9x3py3mz2m3}
		9x^3+y^3=z^2+3,
	\end{equation}
	heuristic arguments suggest that, as $B \to \infty$, the number of integer solutions such that $\max\{|x|,|y|,|z|\}\leq B$ is expected to grow polynomially\footnote{For mixed cubic--square equations such as \eqref{eq:9x3py3mz2m3}, a naive density heuristic considers $|x|,|y|\leq B^{2/3}$ and $|z|\leq B$: there are on the order of $B^{7/3}$ triples, while the values of the left- and right-hand sides of \eqref{eq:9x3py3mz2m3} have scale $B^2$. Ignoring arithmetic obstructions suggests that the equation might have about $B^{1/3}$ integer solutions in this region. This is a motivating heuristic, not a theorem.} in $B$, unless there is a reason (often called ``obstruction'') for the non-existence of solutions. If the search for solutions to such equations returns no quick results, this is clear evidence that such an obstruction may indeed exist and can, at least in principle, be used to prove the non-existence of solutions. The obstructions range from completely elementary, such as modulo-$2$ analysis for $2xyz+1=0$, to more advanced ones discussed in \cite{MR4823864}, and the highly technical Brauer-Manin obstruction preventing integer solutions to \eqref{eq:9x3py3mz2m3}, see \cite{alfaraj2025brauer}. 
	
	For other equations, however, such as, for example, $x^3+y^3+z^3=k$ with fixed values of $k$ such as $k=33$ or $42$, heuristic arguments suggest that the number of integer solutions satisfying $\max\{|x|,|y|,|z|\}\leq B$ grows as $c \log B$ when $B \to \infty$\footnote{For these sum-of-three-cubes equations, we have on the order of $B^3$ triples in the shell $B/2\leq \max\{|x|,|y|,|z|\}\leq B$, with $x^3+y^3+z^3$ of scale $B^3$, suggesting a constant contribution per shell and hence logarithmic growth. Local densities refine the constant; see \cite{MR1146835} and \cite[Section~2.1]{MR4279690}. This prediction is conjectural.}. If $c>0$ is small, this often means that the equation does have integer solutions, but only solutions so large that no direct search could feasibly find them. For such equations, Problem~\ref{prob:3varcub} appears completely hopeless, because the direct search returns no solutions, while all methods for proving the solutions' nonexistence are guaranteed to fail. Surprisingly, we show that there are methods for finding integer solutions for some equations in this category, even when all variables in the solutions are enormous integers with $15$, $20$, or even millions of digits. We first illustrate these methods on simple or well-known examples, and then apply them to solve several equations left open in \cite{MR4823864}.
	
	This paper is organized into eight sections. Section \ref{sec:optdir} gives a short overview of standard methods for finding integer solutions by direct search. Sections \ref{sec:pell} and \ref{sec:ellip} review classical methods for producing large integer solutions. Section \ref{sec:infty} explains how difficult instances of Problem \ref{prob:3varcub} can be solved by first solving Problem \ref{prob:3varcubinf} for easier equations, and gives an overview of some standard techniques for the latter task. Sections \ref{sec:4step} and \ref{sec:nstep} explain a powerful method of Mordell and Schinzel for solving Problem \ref{prob:3varcubinf} for equations of the form $P(x) + Q(y) + xyz = 0$, and its potential to solve certain difficult instances of Problem \ref{prob:3varcub}. Section \ref{sec:open} concludes this work with some exercises and open questions.

	\section{Optimizing the direct search.}\label{sec:optdir}
	
	Before turning to methods for finding enormous integer solutions beyond the reach of direct search, we first outline several ways to optimize direct search for locating moderately large solutions. We start with a very easy example, one of the shortest equations of the form \eqref{eq:3var} that is solvable in integers but all of its integer solutions satisfy
	$
	\max\{|x|,|y|,|z|\}>100.
	$
	
	\begin{example}
		Equation
		\[
		13x^3+y^2+z^2+1=0
		\]
		has a solution $(x,y,z)=(-15,43,205)$.
	\end{example}
	\begin{detail}
		Clearly, it would be unreasonable to check all $(2B+1)^3$ triples with $\max\{|x|,|y|,|z|\}\leq B$. For $B=205$, this requires testing $411^3 \approx 7 \cdot 10^7$ triples. A better strategy is to try all pairs $(x,y)$ with $\max\{|x|,|y|\}\leq B$ and then solve the resulting equation in $z$. With $B=43$, this reduces the problem to solving only $87^2$ one-variable equations, which can be carried out almost instantly in any modern computer algebra system.
	\end{detail} 
	
	The following example is more instructive.
	\begin{example}\label{ex:x3pxmy2pyp5xyzp1} 
		Equation
		\[
		x^3+x-y^2+y+5xyz+1=0
		\]
		has a solution $(x,y,z)=(-140095, 6480113, -615)$. 
	\end{example}
	\begin{detail}
		A naive approach, testing all pairs $(x,z)$ with $\max\{|x|,|z|\}\leq B$ and solving for $y$, would find this solution only when $B=140095$, requiring solving nearly $80$ billion one-variable equations. Instead, we rearrange the equation as
		\[
		x^3+x+1 = y^2-y-5xyz = y(y-1-5xz),
		\]
		which implies that $y$ must divide $x^3+x+1$. Thus, one may try all $x$ with $|x|\leq B$, then all (positive and negative) divisors $y$ of $x^3+x+1$, and finally solve the resulting equations in $z$. This method successfully reaches $B=140095$ and finds the above-mentioned solution in just a few minutes on a standard laptop. 
		
		We could equivalently try all $y$ with $|y|\leq B$, then all divisors $x$ of $-y^2+y+1$. In this example, this approach succeeds only for $B\geq 6480113$. We could also try all $z$ with $|z|\leq B$ and solve for $(x,y)$, which would require only $B=615$. However, for each fixed $z$ the equation becomes an elliptic curve in $(x,y)$. Algorithms for finding integral points on elliptic curves are implemented in computer algebra systems such as \textsc{SageMath} \cite{MR3909428} or \textsc{Magma} \cite{MR1484478}. In this example, however, that route is more computationally intensive, and searching over $x$ up to $B=140095$ is faster than searching over $z$ up to $B=615$. 
	\end{detail} 
	
	More generally, this approach applies to all equations of the form
	\begin{equation}\label{eq:divmeth}
		x_i Q(x_1,x_2,x_3) = R(x_j),
	\end{equation}
	where $Q$ and $R$ are polynomials with integer coefficients, $\{i,j\}\subset\{1,2,3\}$, and $i\neq j$. To search for integer solutions of \eqref{eq:divmeth}, one tests $x_j$ up to some bound $B$, enumerates all (positive and negative) divisors of $R(x_j)$ when $R(x_j)\neq 0$ as candidates for $x_i$, and then solves for the remaining variable. If $R(x_j)=0$, we instead consider the two branches $x_i=0$ and $Q(x_1,x_2,x_3)=0$ separately. As demonstrated in Example \ref{ex:x3pxmy2pyp5xyzp1}, an equation may have several representations of the form \eqref{eq:divmeth} for different pairs $(i,j)$, and in this case some of them may return a solution with a much smaller search bound $B$ than others.
	
	It is also useful to combine this idea with congruence restrictions.
	
	\begin{example}\label{ex:searchcong} 
		Equation
		\begin{equation}\label{eq:shortestopenbook}
			6x^2z + z^2y + 3y^3 + 1 = 0
		\end{equation}
		has a solution $(x,y,z) = (2350866170, -1017461719, 95574914)$.
	\end{example}
	\begin{detail}
		Equation \eqref{eq:shortestopenbook} is the shortest equation for which Problem~\ref{prob:3varcub} was left open in \cite[Section~8.3]{MR4823864}. Equation \eqref{eq:shortestopenbook} is of the form \eqref{eq:divmeth} with $(x_i,x_j)=(z,y)$. The above method suggests trying all $y$ with $|y|\leq B$ and then searching for $z$ among (positive and negative) divisors of $3y^3+1$. However, no solutions appear even for $B=10^9$. On the other hand, analysis modulo $12$ shows that $y$ must satisfy $y \equiv 5 \pmod{12}$. This reduces the search space by a factor of $12$, and indeed a solution is found with $t=-84788477$ in $y=12t+5$, yielding the triple $(x,y,z)$ above. 
		This solution was first reported by Dmitry Ezhov on MathOverflow.\footnote{\url{https://mathoverflow.net/q/466803/}}
	\end{detail}
	
	The following example combines congruence restrictions with quadratic reciprocity theory.
	\begin{example}\label{ex:searchcongquad} 
		Equation
		\begin{equation}\label{eq:smallestopenbook}
			2+2 x+x^3-y^2-x y^2+x z^2 = 0
		\end{equation}
		has a solution $(x, y, z) = (-252123662, 432516060, 351431075)$.
	\end{example}
	\begin{detail}
		The existence of an integer solution to \eqref{eq:smallestopenbook} was asked as Open Question~7.49 of \cite{MR4823864}. A solution was later reported by Eugene Go on MathOverflow\footnote{\url{https://mathoverflow.net/q/459745}}.
		
		Analysis modulo $16$ shows that $x$ can only be $2,5,6$ or $13$ modulo $16$. But the equation implies that $x$ is a divisor of $y^2-2$, and quadratic reciprocity theory implies that all odd prime factors of $y^2-2$ are $\pm 1$ modulo $8$. This eliminates the cases $5,6$ and $13$ modulo $16$, and forces $x$ to be $2$ modulo $16$. 
		Further, the equation can be rewritten as $(x+1)(3-x+x^2-y^2+z^2)=z^2+1$, which implies that $x+1$ is a divisor of $z^2+1$. But quadratic reciprocity theory implies that all odd prime factors of $z^2+1$ are $1$ modulo $4$. Because $x+1$ is equal to $3$ modulo $4$, this is possible only if $x<0$. Further, modulo $3$ analysis shows that $x$ is $1$ modulo $3$, hence $x=-48n-14$ for integer $n\geq 0$. The conditions that all prime factors of $24n+7=-x/2$ are $\pm 1$ modulo $8$ and all prime factors of $48n+13=-(x+1)$ are $1$ modulo $4$ allow us to sieve out a large portion of the candidate values of $n$. For the surviving $n$, we compute candidate $y$ such that $x$ divides $y^2-2$, and, for each such $y$, find $z$ from \eqref{eq:smallestopenbook} and check if it is an integer. The value $n=5252576$ leads to the stated solution.
	\end{detail}

	The above equations arose in the project \cite{MR4823864} of systematically solving Problem~\ref{prob:3varcub} for all three-variable cubic equations ordered by length. A natural related project is to study only \emph{symmetric} equations, i.e., those invariant under permutations of variables. The most interesting examples of such equations of length $l<15$ are the equation
	\begin{equation}\label{eq:x3y3z3pxyzp5}
		x^3+y^3+z^3+xyz+5=0,
	\end{equation}
	and equations of the form
	\begin{equation}\label{eq:x3y3z3}
		x^3+y^3+z^3=k
	\end{equation}
	with $k=30,33,42$.
	
	\begin{example}\label{ex:x3y3z3pxyzp5} 
		Equation \eqref{eq:x3y3z3pxyzp5} has a solution $(x,y,z) = (3028982, 3786648, -3480565)$.
	\end{example}
	\begin{detail} 
		Problem~\ref{prob:3varcub} for equation \eqref{eq:x3y3z3pxyzp5} was posted on MathOverflow\footnote{\url{https://mathoverflow.net/q/400714/}} and remained unsolved for more than six months. The equation does not directly fit the form \eqref{eq:divmeth}, and naive pair searches $(x,y)$ with $\max\{|x|,|y|\}\leq B$ yielded no solutions for $B=10,000$. It was eventually solved by reducing it to the form \eqref{eq:divmeth} after linear substitutions. First, set $y=t-z$ to cancel $z^3$, obtaining
		\[
		t^3+x^3 - 3t^2 z + txz + 3tz^2 - xz^2 + 5 = 0,
		\]
		which is quadratic in $z$. The coefficient of $z^2$ is $3t-x$, suggesting the substitution $x=3t+u$. This yields
		\[
		28 t^3 + 27 t^2 u + 9 t u^2 + u^3 + t u z - u z^2 + 5 = 0,
		\]
		which can be rewritten in the form \eqref{eq:divmeth} as
		\[
		u(27t^2+9tu+u^2+tz-z^2) = -(28t^3+5).
		\]
		Now one can try $t$ with $|t|\leq B$, take $u$ as a (positive or negative) divisor of $28t^3+5$, and solve for $z$. Any integer solution $(u,t,z)$ produces $x=3t+u$ and $y=t-z$. Using this method, we found the listed solution
		in just a few hours on a standard laptop. Such a solution would be completely infeasible to locate by the naive pair search.
	\end{detail}
	
	Equations of the form \eqref{eq:x3y3z3} are classical and well studied. Since every cube is congruent to $0$ or $\pm 1$ modulo $9$, equation \eqref{eq:x3y3z3} has no integer solutions for $k \equiv 4,5 \pmod{9}$. In 1992, Heath-Brown \cite{MR1146835} conjectured that \eqref{eq:x3y3z3} has infinitely many integer solutions for all other $k$. 
	
	\begin{example}\label{ex:sumcubes} 
		Equation \eqref{eq:x3y3z3} is solvable in integers for $k=30,33,42$: 
		\[
		(-283059965)^3 + (2220422932)^3 + (-2218888517)^3 = 30,
		\]
		\[
		8866128975287528^3 + (-8778405442862239)^3 + (-2736111468807040)^3 = 33,
		\]
		\[
		(-80538738812075974)^3 + 80435758145817515^3 + 12602123297335631^3 = 42.
		\]	
	\end{example}
	\begin{detail} 
		Using the substitution $y=t-z$, one can rewrite equation \eqref{eq:x3y3z3} in the form \eqref{eq:divmeth}:
		\[
		t(t^2 - 3tz + 3z^2) = k - x^3.
		\]
		With either access to a supercomputer or by letting a laptop run for about a week, this method suffices to reproduce a solution for $k=30$, first found by Bernstein in 1999. The cases $k=33$ and $k=42$ proved more difficult. Many refinements specific to \eqref{eq:x3y3z3} have been developed to speed up the search. Elsenhans and Jahnel \cite{MR2476583} pushed the bound to $B:=\max\{|x|,|y|,|z|\}\leq 10^{14}$, Huisman \cite{huisman2016newer} to $B\leq 10^{15}$, still without success. Finally, in 2019, Booker \cite{MR3983550} found a solution for $k=33$, and Booker and Sutherland resolved the $k=42$ case, subsequently published in \cite{MR4279690}. This completed Problem \ref{prob:3varcub} for equation \eqref{eq:x3y3z3} in the range $1\leq k\leq 113$, leaving $k=114$ as the next open case.
	\end{detail}
	
	These examples show that, with substantial ingenuity, advanced optimization, and powerful supercomputers, direct search can uncover solutions with variables as large as $17$-digit integers. But what if every integer solution to an equation involves variables of at least $20$, $50$, or even millions of digits? In the next sections, we survey methods capable of efficiently constructing such enormous solutions for certain families of equations.

	\section{Equations reducible to Pell's equation.}\label{sec:pell}
	
	A classical example of an equation whose integer solution with the smallest positive $|y|$ can be enormous yet still efficiently computable is
	\begin{equation}\label{eq:Pell}
		x^2 - d y^2 = 1,
	\end{equation}
	where $d$ is a positive integer that is not a perfect square. Equation \eqref{eq:Pell} is known as \emph{Pell's equation}. It is always solvable in positive integers $(x,y)$, but the smallest such solution can be much larger than $d$. 
	
	\begin{example}\label{ex:Pell114} 
		When $d=109$, the positive integer solution to \eqref{eq:Pell} with the smallest $y$ is
		\begin{equation}\label{eq:sol109}
			(x,y) = (158070671986249, 15140424455100). 
		\end{equation}
	\end{example}
	\begin{detail}
		The key idea is that if $(x,y)$ is a solution to $x^2 - dy^2 = 1$ in positive integers, then $\tfrac{x}{y}$ provides a very good rational approximation to $\sqrt{d}$. For any irrational $\alpha$, good rational approximations are obtained from its \emph{continued fraction expansion}: define $z_0=\alpha$ and, iteratively, $z_{n+1}=(z_n-\lfloor z_n \rfloor)^{-1}$, $n\geq 0$,
		where $\lfloor z \rfloor$ denotes the greatest integer $\leq z$. Then
		\begin{equation}\label{eq:contfrac}
			\alpha = \lfloor z_0 \rfloor + \cfrac{1}{\lfloor z_1 \rfloor + \cfrac{1}{\lfloor z_2 \rfloor + \cfrac{1}{\lfloor z_3 \rfloor + \dots}}},
		\end{equation}
		and the sequence $\lfloor z_0 \rfloor, \lfloor z_1 \rfloor, \lfloor z_2 \rfloor, \dots$ is called the \emph{continued fraction expansion} of $\alpha$. Truncating \eqref{eq:contfrac} gives the standard rational approximations of $\alpha$.
		
		In our case $\alpha=\sqrt{109}$, 
		and the continued fraction expansion of $\sqrt{109}$ begins with
		\[
		10; 2,3,1,2,4,1,6,6,1,4,2,1,3,2,20, \dots
		\]
		The corresponding rational approximations to $\sqrt{109}$ start with
		\[
		\frac{10}{1},\ \frac{21}{2},\ \frac{73}{7},\ \frac{94}{9},\ \frac{261}{25},\ \frac{1138}{109},\ \frac{1399}{134},\ \frac{9532}{913},\ \dots
		\]
		The $30$th approximation is
		\[
		\frac{158070671986249}{15140424455100},
		\]
		whose numerator and denominator are exactly the solution \eqref{eq:sol109}. 
	\end{detail} 
	
	Our success in Example \ref{ex:Pell114} was not an accident: for every non-square positive integer $d$, the continued fraction expansion of $\sqrt{d}$ is eventually periodic \cite[Theorem 2.1.19]{MR3362224}. If $\tfrac{x_n}{y_n}$, $n=1,2,\dots$, are its convergents, then one of them gives the positive integer solution $(x,y)$ to \eqref{eq:Pell} with the smallest $y$; see, e.g., \cite[Section~3.3]{MR3362224}. 
	
	Moreover, a modification of this method \cite[Section~4.3]{MR3362224} can, for any $d>0$ not a perfect square and any $m\neq 0$, either compute an integer solution to the generalized Pell-type equation
	\begin{equation}\label{eq:genPell}
		x^2 - d y^2 = m,
	\end{equation}
	or certify that it has no integer solutions. Moreover, if solutions to \eqref{eq:genPell} exist, then there are infinitely many of them, and this infinite family of solutions can be explicitly described \cite[Section~4.4]{MR3362224}. This method extends further to general two-variable quadratic equations
	\begin{equation}\label{eq:genquad}
		ax^2 + bxy + cy^2 + dx + ey + f = 0,
	\end{equation}
	since every such equation is either elementary or reducible, by a linear change of variables, to equation \eqref{eq:genPell} with possibly some congruence constraints on the variables \cite[Section~3.1.7]{MR4823864}, and the solutions to \eqref{eq:genPell} with such constraints can still be described by methods of \cite[Section~4.4]{MR3362224}. In practice, one need not solve \eqref{eq:genquad} by hand, as the procedure is implemented in many computer algebra systems and in online solvers such as \cite{Alpern}.
	
	\medskip
	
	This method efficiently produces astronomically large solutions to three-variable equations that reduce to two-variable quadratics after fixing one of the variables.
	
	\begin{example}\label{ex:Pell3var} 
		Equation
		\begin{equation}\label{eq:2x2py2p15xyzp1}
			2 x^2 + y^2 + 15 x y z + 1 = 0
		\end{equation}
		has a solution
		\begin{equation}\label{eq:2x2py2p15xyzp1sol}
			(x,y,z) = (-4743392230761615119582962,\ 211026059533155686772201,3).
		\end{equation}
	\end{example}
	\begin{detail}
		Equation \eqref{eq:2x2py2p15xyzp1} can be written in the form \eqref{eq:divmeth} as 
		\[
		y(y+15xz)=-(2x^2+1) \quad \text{or} \quad x(2x+15yz)=-(y^2+1),
		\]
		but exhaustive searches with $|x|\leq B$ or $|y|\leq B$ found no solutions for $B=10^5$. Instead of increasing $B$, let us treat \eqref{eq:2x2py2p15xyzp1} as a quadratic equation in $(x,y)$ with parameter $z$. For each fixed $z$, we may test the solvability in $(x,y)$. No solutions appear for $|z|\leq 2$, but for $z=3$ the solver \cite{Alpern} produces the solution \eqref{eq:2x2py2p15xyzp1sol}. 
	\end{detail}
	
	In \eqref{eq:2x2py2p15xyzp1sol}, $y$ has $24$ digits, and $|x|$ is even larger. Such a solution lies beyond the reach of any direct search.

	\section{Homogeneous equations and elliptic curves.}\label{sec:ellip}
	
	In the previous sections we studied Problem~\ref{prob:3varcub} for (a) general three-variable cubic equations, and (b) symmetric ones. Another natural class consists of \emph{homogeneous equations}, i.e., equations in which all monomials have the same degree $d$ (in our case $d=3$). For such equations, Problem~\ref{prob:3varcub} has a trivial ``Yes'' answer, since $x=y=z=0$ is always a solution. 
	Therefore, for this category we consider Problem \ref{prob:3varcubpos}, asking for solutions in \emph{positive integers} $x,y,z$. Many homogeneous cubic equations in three variables do admit positive integer solutions, but the minimum possible value of $\max\{x,y,z\}$ can be extremely large. 
	
	Such solutions can often be obtained by applying the basic theory of elliptic curves. Equations of the form
	\begin{equation}\label{eq:ellshort}
		x^3-y^2z+axz^2+bz^3=0,
	\end{equation}
	with integers $a,b$ such that $4a^3+27b^2 \neq 0$, are elliptic curves in Weierstrass form written in homogeneous coordinates. A nonsingular plane cubic with a rational point can be transformed over $\mathbb{Q}$ into a Weierstrass equation by a birational change of variables \cite{MR2514094}. 
	If $(x,y,z)$ is an integer solution of \eqref{eq:ellshort} with $z\neq 0$, then 
	$(X,Y)=(x/z,y/z)$ is a rational point on the affine curve
	\begin{equation}\label{eq:ellshortaff}
		Y^2 = X^3+aX+b.
	\end{equation}
	It is a classical fact that the set of rational points on \eqref{eq:ellshortaff}, with the point at infinity $O$ adjoined, forms a group: if $P_1=(X_1,Y_1)$ and $P_2=(X_2,Y_2)$ are two rational points, then the line through them, if nonvertical, intersects \eqref{eq:ellshortaff} in a third rational point $(X_3,Y_3)$, and its reflection $P_3=(X_3,-Y_3)$ is defined as $P_1+P_2$. If $P_1=P_2$, the tangent at $P_1$ is used instead of a secant \cite{MR2514094}. A vertical secant or tangent gives the sum $O$, which is the identity of the group.  
	
	In homogeneous coordinates \eqref{eq:ellshort}, the addition law can be expressed by explicit formulas,  
	see \cite[Section~3.4.4]{MR4823864}. Here a nonzero integer triple represents the projective point $[x:y:z]$; multiplying all three coordinates by the same nonzero rational number does not change that point. Starting from a nontrivial integer solution $P=(x,y,z)\neq (0,0,0)$ of \eqref{eq:ellshort}, one may compute $2P=P+P$, $3P=2P+P$, and so on. If points $nP$, $n=1,2,\dots$ are all distinct, then $P$ is a point of infinite order. In that case, repeated additions produce infinitely many integer solutions of \eqref{eq:ellshort}, and with luck one finds a solution corresponding to positive integers in the original equation.
	
	\begin{example}\label{ex:ellcurve1} 
		Equation
		\begin{equation}\label{eq:x3my2zp11z3}
			x^3+y^2z-18z^3=0
		\end{equation}
		has a solution in positive integers 
		\begin{equation}\label{eq:x3my2zp11z3sol}
			(x,y,z) = (1370314188915,\, 1999743249547,\, 661914925875).
		\end{equation}
	\end{example}
	\begin{detail}  
		Substitution $z \mapsto -z$ transforms \eqref{eq:x3my2zp11z3} into
		\begin{equation}\label{eq:weitrans}
			x^3 - y^2z + 18z^3=0,
		\end{equation}
		which is of the form \eqref{eq:ellshort}. A simple search yields the point $P=(7,19,1)$. This corresponds to $(7,19,-1)$ on \eqref{eq:x3my2zp11z3}, which is not positive. Changing signs of $y$ or scaling by $-1$ does not resolve this.  
		
		We therefore compute multiples of $P$. While point
		$
		2P = (52934,\, 238537,\, 54872)
		$
		produces another solution to \eqref{eq:x3my2zp11z3} with a negative $z$, the negative of the next multiple,
		\[
		-3P = (1370314188915,\, 1999743249547,\, -661914925875)
		\]
		corresponds to precisely the positive integer solution \eqref{eq:x3my2zp11z3sol}. 
	\end{detail} 
	
	\medskip
	
	In our computations this approach has been remarkably powerful. 
	For many homogeneous three-variable cubic equations, either (i) the equation is reducible or defines a genus $0$ curve, in which case it can be solved by elementary arguments, or (ii) the following general plan succeeded:
	\begin{enumerate}
		\item[(a)] reduce the equation to \eqref{eq:ellshort}--\eqref{eq:ellshortaff} by a rational change of variables,
		\item[(b)] either prove that \eqref{eq:ellshortaff} has finitely many rational points and determine them, or else find a point $P$ of infinite order,
		\item[(c)] compute $\pm P, \pm 2P, \pm 3P, \dots$ until one corresponds to a positive integer solution of the original equation.
	\end{enumerate}
	These steps can often be carried out with the aid of standard computer algebra systems such as \textsc{SageMath} \cite{MR3909428} or \textsc{Magma} \cite{MR1484478}; see \cite[Section~3.4.4]{MR4823864} for explicit instructions and examples. We do not mean that the process is uniformly effortless or guaranteed to succeed in every case: in difficult examples, substantial computation and some human guidance may still be needed, especially because the first positive solution can be extraordinarily large. 
	
	\begin{example}\label{ex:ellcurve2} 
		Equation
		\begin{equation}\label{eq:hugeell}
			\frac{x}{y+z} + \frac{y}{x+z} + \frac{z}{x+y} = 4,
		\end{equation}
		which becomes a homogeneous cubic after clearing denominators, has a solution\footnote{\url{https://mathoverflow.net/q/227713}} 
		\[
		\begin{aligned}
			x &= 4373612677928697257861252602371390152816537558161613618621437993378423467772036, \\
			y &= 36875131794129999827197811565225474825492979968971970996283137471637224634055579, \\
			z &= 154476802108746166441951315019919837485664325669565431700026634898253202035277999,
		\end{aligned}
		\]
		with $z$ an 81-digit integer. No solution in positive integers with smaller $\max\{x,y,z\}$ is known. 
		
		Even more dramatically, for the variant of \eqref{eq:hugeell} with right-hand side $178$, the smallest known positive integer solution has $\max\{x,y,z\}$ equal to a $173112152$-digit number; see \cite{MR3299585} and \cite[Table 2]{MR5002474}.
	\end{example}

	\section{Infinitely many integer solutions by easy methods.}\label{sec:infty}
	
	We now return to Problem \ref{prob:3varcub} for general (non-homogeneous) three-variable cubic equations, where the task is to determine the existence of any integer solution, not necessarily a positive one. An example of a cubic equation that resisted the methods described in Sections \ref{sec:optdir} and \ref{sec:pell} is
	\begin{equation}\label{x3px2py2p9xyzp1}
		x^3+x^2+y^2+9xyz+1=0.
	\end{equation}
	Heuristics suggested that this equation was likely to have integer solutions. However, an extensive search up to $|y|\leq 10^8$ and $|x|\leq 3\cdot 10^8$ produced no results. 
	
	In Section \ref{sec:ellip}, we solved a homogeneous cubic by starting from an easily found solution, repeatedly applying the elliptic curve group law, and then selecting the ``special'' solution we needed (namely, one in positive integers). Here we pursue a similar strategy. Observe that finding a solution to \eqref{x3px2py2p9xyzp1} is equivalent to finding a ``special'' solution to the simpler equation
	\begin{equation}\label{x3px2py2pxyzp1}
		x^3+x^2+y^2+xyz+1=0,
	\end{equation}
	where now a solution $(x,y,z)$ is ``special'' if $z$ is divisible by $9$. Our plan is therefore:
	\begin{itemize}
		\item[(a)] develop an explicit method for producing integer solutions to \eqref{x3px2py2pxyzp1}; 
		\item[(b)] keep producing such solutions until one is found with $z\equiv 0 \pmod{9}$. 
	\end{itemize}
	
	
	The key challenge is step (a). Ideally, we would like to solve Problem \ref{prob:3varcubinf} for this equation, by producing an explicit infinite family of integer solutions. 
	A variety of methods for solving this problem are discussed in \cite[Chapter~5]{MR4823864}. Below we briefly survey some standard approaches. 
	
	\paragraph{Fixing one variable.} 
	One possibility is to fix one of the variables so that the resulting two-variable equation has infinitely many solutions. For quadratic equations in two variables,
	\[
	ax^2 + bxy + cy^2 + dx + ey + f = 0,
	\]
	there is a general algorithm to decide the finiteness of solutions \cite[Theorem~3.60]{MR4823864}. In particular, Gauss’ theorem \cite[Proposition~3.14]{MR4823864} guarantees infinitely many integer solutions provided that:
	\begin{itemize}
		\item[(i)] there is at least one integer solution,
		\item[(ii)] the discriminant $D=b^2-4ac$ is positive and not a perfect square,
		\item[(iii)] $\Delta=4acf+bde-ae^2-cd^2-fb^2 \neq 0$.
	\end{itemize}
	For example, in equation \eqref{eq:2x2py2p15xyzp1}, already encountered in Example \ref{ex:Pell3var}, taking $z=3$ makes conditions (i)--(iii) easy to verify, so \eqref{eq:2x2py2p15xyzp1} has infinitely many integer solutions even with $z$ fixed to $3$.  
	
	
	\paragraph{Polynomial parametrizations.}
	Another method is to find polynomials $X(u), Y(u), Z(u)$ with integer coefficients, not all constant, such that $P(X(u),Y(u),Z(u))\equiv 0$. This provides an explicit infinite family of solutions. 
	\begin{example}\label{ex:polysearch}
		Equation
		\begin{equation}\label{x3py2zpz2p1}
			z^2 + y^2 z + x^3 + 1 = 0
		\end{equation}
		has the following parametric family of solutions in non-constant polynomials:
		$$
		x = X(u)=-1 - 12 u^4, \quad y = Y(u) = 24u^5 + 3u,  \quad z = Z(u)=3u^2.
		$$
	\end{example}
	\begin{detail}
		To find polynomials $X(u)$, $Y(u)$ and $Z(u)$ by direct search, we would need to search for three polynomials of degree up to $5$ and coefficients up to $24$. Instead, we may note that \eqref{x3py2zpz2p1} is easy to solve in $(y,z)$ for any fixed $x$. This allows us, for any candidate polynomial $X(u)$, to check whether \eqref{x3py2zpz2p1} is solvable for $x=X(u)$ for integers $u$ up to, for example, $|u|\leq 10$. In this example, this is the case for $X(u)=-1 - 12 u^4$. To guess $Y(u)$ and $Z(u)$, it is convenient to substitute the powers of $10$. For $u=10$, the equation with $x=-1-12\cdot 10^4$ has four solutions; the simplest one is $(y,z)=(2400030, 300)$. We also tried $u=100$, and for $x=-1-12\cdot 100^4$ one of the solutions is $(y,z)=(240000000300,30000)$. From this, it is easy to guess that $Y(u) = 24u^5 + 3u$ and $Z(u)=3u^2$. This guess can then be rigorously verified by direct substitution.
	\end{detail}
	
	Example \ref{ex:polysearch} is discussed in \cite[Section 5.6.1]{MR4823864}. We next discuss two equations which were left open in \cite{MR4823864}.
	
	\begin{example}\label{ex:param1}
		Equation 
		\begin{equation}\label{eq:z2py2zpx3pxp1}
			z^2 + y^2z + x^3 + x + 1 = 0
		\end{equation}
		has infinitely many integer solutions, as certified by
		\begin{equation}\label{eq:z2py2zpx3pxp1sol}
			x= -108u^4 - 24u^2 - 2, \quad y= 36u^3 + 2u, \quad z=648u^6 + 288u^4 + 50u^2 + 3.
		\end{equation}
	\end{example}
	\begin{detail}
		If we tried to apply the method of Example \ref{ex:polysearch}, we would need to search for $x=X(u)$ among degree-$4$ polynomials whose coefficients have absolute value at most $108$. Because there are $5$ coefficients and $108\cdot 2+1=217$ options for each, we would need to consider $(217)^5 \approx 5\cdot 10^{11}$ candidate polynomials $X(u)$ in an exhaustive search. Instead of a systematic search, let us look for solutions of the form $x = au^4 + bu^2 + c$, $y = pu^3 + qu$, $z = ru^6 + su^4 + tu^2 + v$. This is natural because then $x^3$, $z^2$ and $y^2z$ all have matching degree $12$. We next substitute this back into \eqref{eq:z2py2zpx3pxp1}, expand and match coefficients of $u^n$ for all $n$. One nice solution of that coefficient system is $(a, b, c, p, q, r, s, t, v) = (-108,-24,-2, 36, 2, 648, 288, 50, 3)$, which gives \eqref{eq:z2py2zpx3pxp1sol}.
	\end{detail}
	
	\begin{example}\label{ex:param2}
		Equation 
		\begin{equation}\label{eq:z2py2zmzpx3p2}
			z^2 + y^2z - z + x^3 + 2 = 0
		\end{equation}
		has infinitely many integer solutions, as certified by the family
		\begin{equation}\label{eq:z2py2zmzpx3p2sol}
			\begin{aligned}
				x&=-804357000u^4+96868800u^3-4374720u^2+88176u-672,\\
				y&=-864900u^3+78120u^2-2352u+26,\\
				z&=-23189612310000u^6+4189091256000u^5-315307944000u^4\\
				&\qquad\;\;+12675282480u^3-287419104u^2+3490368u-17761.
			\end{aligned}
		\end{equation}
	\end{example}
	\begin{detail}
		Equation \eqref{eq:z2py2zmzpx3p2} can be rewritten as $x^3 = -\left( z^2 + (y^2 - 1)z + 2 \right)$. Let us search for a substitution of the form $y=as+b$, $z = cs^2 + ds + e$, where $s$ is a variable and $a,b,c,d,e$ are coefficients, which reduces the equation to $x^3=As^4+Bs^3=s^3(As+B)$ for some $A,B$. The last equation has infinitely many integer solutions provided that $As+B$ is a perfect cube for infinitely many values of $s$. In this example, $y = s + 2$ and $z = -31s^2 + 4s - 1$ reduce the equation to $x^3 = s^3(368 - 930s)$. Hence, we need $368 - 930s$ to be a perfect cube, say $t^3$. We have $t^3 \equiv 368$ modulo $930$ when $t=930u-28$ for integer $u$. Then 
		$$
		s=\frac{368-t^3}{930} = -864900u^3+78120u^2-2352u+24,
		$$
		and $x,y,z$ can be computed by $x=st$, $y=s+2$ and $z=-31s^2 + 4s - 1$. A parametrization as large as \eqref{eq:z2py2zmzpx3p2sol} is well beyond the reach of a direct search, as in Example \ref{ex:polysearch}, and is also difficult to find by coefficients matching, as in Example \ref{ex:param1}.
	\end{detail}
	
	Problem \ref{prob:3varcubinf} for equations \eqref{eq:z2py2zpx3pxp1} and \eqref{eq:z2py2zmzpx3p2} was left open in \cite[Section 5.5.1]{MR4823864} and was later submitted to the FrontierMath Open Problems collection\footnote{\urlstyle{same}Problem-specific record (update of March~5, 2026): \url{https://epoch.ai/frontiermath/open-problems/small-diophantine}; solution record: \url{https://epoch.ai/files/open-problems/small-diophantine-two-families.pdf}.}, which is used to test the ability of new AI models to solve open problems in mathematics. Just a few weeks after submission, both problems were solved by ChatGPT-5.4 Pro.
	
	
	
	
	
	\paragraph{Two-variable substitutions.}
	A more powerful hybrid approach is to substitute
	\begin{equation}\label{eq:2varsub}
		(x,y,z)=(X(u,v),Y(u,v),Z(u,v)),
	\end{equation}
	with $X,Y,Z$ polynomials in two variables with integer coefficients. The equation then reduces to $Q(u,v)=0$ for some polynomial $Q$. The aim is to find a substitution \eqref{eq:2varsub} for which this equation has infinitely many solutions in integers $(u,v)$. If these pairs $(u,v)$ generate infinitely many distinct triples $(x,y,z)$ in \eqref{eq:2varsub}, this gives infinitely many integer solutions to the original equation. This idea has been suggested by Tomita on MathOverflow\footnote{\url{https://mathoverflow.net/q/411958}}.
	
	
	\begin{example}\label{ex:x3py2pxyzm2}
		Equation 
		\begin{equation}\label{eq:x3py2pxyzm2}
			x^3+y^2+xyz-2=0
		\end{equation}
		has infinitely many integer solutions.
	\end{example}
	\begin{detail}
		The substitution $(x,y,z)=(6u^2+1,v,6u)$ reduces \eqref{eq:x3py2pxyzm2} to
		\[
		v^2+6u(6u^2+1)v+(6u^2+1)^3-2=0.
		\]
		For fixed $u$ this is quadratic in $v$, and solvable in integers precisely when
		\[
		(6u(6u^2+1))^2 - 4((6u^2+1)^3-2) = (12u^2-2)^2(3u^2+1)
		\]
		is a perfect square, which occurs if and only if $3u^2+1=t^2$ is solvable. The latter equation has the integer solution $(u,t)=(0,1)$, discriminant $D=12$, and $\Delta=12$, so Gauss' theorem gives infinitely many integer solutions. For each of them,
		\[
		v=-3u(6u^2+1)\pm(6u^2-1)t
		\]
		is an integer. Since a fixed $u$ permits at most two values of $t$, the values of $|u|$, and hence of $x=6u^2+1$, are unbounded.  
	\end{detail}
	
	
	\paragraph{Recursions and transformations.}
	A different approach is to construct a recursion, i.e. a transformation that maps any solution of $P(x,y,z)=0$ to a new solution. Iterating such a map produces infinitely many solutions, provided that the map does not go along a cycle. 
	
	A celebrated example of such recursion is Vieta jumping. If $x=x_1$ is a solution of a quadratic $x^2+ax+b=0$, then so is $x_2=-a-x_1$. This technique applies, for example, to the famous Markoff equation
	\begin{equation}\label{eq:Markoff}
		x^2+y^2+z^2 = 3xyz, \qquad x,y,z>0.
	\end{equation}
	For fixed $y,z$, the equation is quadratic in $x$, so the transformation
	$
	(x,y,z)\mapsto (3yz-x,y,z)
	$
	maps positive integer solutions to positive integer solutions, since $3yz-x=(y^2+z^2)/x>0$. For instance, $(1,1,1)\mapsto (2,1,1)$. Viewing the equation as quadratic in $y$ or $z$ yields analogous transformations, and permutation symmetry is also available. In fact, it is known \cite[Section~4.1.6]{MR4823864} that all positive integer solutions to \eqref{eq:Markoff} arise in this way from $(1,1,1)$.  
	
	
	We next present a less familiar example of a recursive argument. We will solve Problem \ref{prob:3varcubinf} for the cubic equation
	\begin{equation}\label{eq:y2pz2mx3m1}
		y^2+z^2=x^3-1
	\end{equation}
	using the following more general result.
	
	\begin{proposition}\label{prop:y2pz2mxdm1}
		Let $d\geq 1$ be an integer. Assume that equation 
		\begin{equation}\label{eq:y2pz2mxdm1}
			y^2+z^2=x^d-1
		\end{equation}
		has an integer solution $(x_0,y_0,z_0)$ with $x_0\geq 2$, such that $x_0^d+1$ is also representable as a sum of two integer squares. Then \eqref{eq:y2pz2mxdm1} is solvable in $(y,z)$ for every $x$ of the form $(x_0)^{2^n}$, $n=0,1,2,\dots$. In particular, \eqref{eq:y2pz2mxdm1} has infinitely many integer solutions.  
	\end{proposition}
	\begin{proof}
		Let us prove the statement using induction on $n$. If $n=0$, then $x=x_0$, and $(y,z)=(y_0,z_0)$ is a solution to \eqref{eq:y2pz2mxdm1}. Now assume that the statement is true for $n$, that is, $(x_0)^{d \cdot 2^n}-1 = (x_0^d)^{2^n}-1$ is a sum of two squares. Then
		$$
		(x_0)^{d\cdot 2^{n+1}} - 1 = (x_0^d)^{2^{n+1}} - 1 = ((x_0^d)^{2^n} - 1)((x_0^d)^{2^n} + 1).
		$$	
		It is clear that $(x_0^d)^{2^n} + 1$ is the sum of two squares for $n\geq 1$, while for $n=0$ this is assumed in the statement of the proposition. It is also known that if $a$ and $b$ are sums of two squares, so is $a\cdot b$. Thus, $(x_0)^{d\cdot 2^{n+1}} - 1$ is the sum of two squares.
	\end{proof}
	
	\begin{example}\label{ex:y2pz2mx3m1}
		Equation \eqref{eq:y2pz2mx3m1} has infinitely many integer solutions.
	\end{example}
	\begin{detail}
		An easy search returns that the conditions of Proposition \ref{prop:y2pz2mxdm1} are satisfied for $x_0=203$, because both $203^3-1 = 1265^2 + 2601^2$ and $203^3+1 = 42^2 + 2892^2$ are the sums of two integer squares.
	\end{detail}	
	
	It has been left open in \cite[Section 8.3.1]{MR4823864} whether equation $y^2+z^2=x^5-1$ has infinitely many integer solutions. This was answered positively by Jeremy Rouse\footnote{Personal communication.}, who proved Proposition \ref{prop:y2pz2mxdm1} and noticed that for $d=5$ its conditions are satisfied by $x_0=3$, because both $3^5-1 = 11^2 + 11^2$ and $3^5+1 = 12^2 + 10^2$ are the sums of two integer squares.
	
	Equation \eqref{eq:y2pz2mx3m1} has the form $y^2+z^2=P(x)$ for a cubic polynomial $P(x)$. See recent work \cite{grechuk2026polynomial} for more methods for solving Problem \ref{prob:3varcubinf} for equations of this form, or, more generally, for equations of the form 
	$$
		a y^2 + b y z + c z^2 = P(x)
	$$
	for some integers $a,b,c$. 
	
	\medskip
	
	We were not able to use any of the listed standard techniques to prove that equation \eqref{x3px2py2pxyzp1} has infinitely many integer solutions. This sets the stage for introducing a deeper idea.

	\section{The four-step recursion.}\label{sec:4step}
	
	In this section, we present a method for producing integer solutions to 
	equation \eqref{x3px2py2pxyzp1}, which in turn allows us to find an integer solution to \eqref{x3px2py2p9xyzp1}. The main idea of the method was suggested by Denis Shatrov on MathOverflow\footnote{\url{https://mathoverflow.net/q/466362}}.
	
	\begin{example}\label{prop:x3px2py2pxyzp1}
		There is a method for producing integer solutions to \eqref{x3px2py2pxyzp1} other than direct search.
	\end{example}
	\begin{detail} 
		For fixed $(x,z)$, equation \eqref{x3px2py2pxyzp1} is quadratic in $y$, which gives rise to the following Vieta jumping transformation:
		\begin{equation}\label{x3px2py2pxyzp1Vieta}
			(x,y,z) \longmapsto (x,-xz-y,z) = \left(x,\frac{x^3+x^2+1}{y},z\right).
		\end{equation}
		This maps integer solutions of \eqref{x3px2py2pxyzp1} to other integer solutions.  
		For example, starting with $(x,y,z)=(-2,1,-1)$ we obtain $(-2,-3,-1)$.  
		However, applying \eqref{x3px2py2pxyzp1Vieta} twice brings us back to the starting solution. Thus this transformation alone cannot generate many distinct solutions, and we need an additional operation. Unfortunately, when $y,z$ are fixed, the equation is cubic in $x$, so a simple Vieta-type jump is not available in that case.
		
		From \eqref{x3px2py2pxyzp1} we deduce that $(x,y)$ are nonzero, coprime integers satisfying
		\[
		x^3+x^2+1 \equiv 0 \pmod{y}, 
		\qquad
		y^2+1 \equiv 0 \pmod{x}.
		\]
		Define
		$
		X=(y^2+1)/x,
		$
		which is an integer coprime to $y$. Modulo $y$ we then have
		\[
		0 \equiv X^3(x^3+x^2+1) = (y^2+1)^3+(y^2+1)^2X+X^3 \equiv X^3+X+1.
		\]
		Thus,
		\begin{equation}\label{eq:syst1}
			X^3+X+1 \equiv 0 \pmod{y}, 
			\qquad
			y^2+1 \equiv 0 \pmod{X}.
		\end{equation}
		It follows that $X^3+X+y^2+1$ is divisible by $Xy$, and hence
		\[
		Z=-\frac{X^3+X+y^2+1}{Xy}
		= -\frac{x^3+x^2+(y^2+1)^2}{x^2y}
		\]
		is an integer. In particular, $X^3+X+y^2+1+XyZ=0$.  
		Therefore the transformation
		\begin{equation}\label{eq:trans2}
			(x,y,z) \longmapsto \left(\frac{y^2+1}{x},\, y,\,
			-\frac{x^3+x^2+(y^2+1)^2}{x^2y}\right)
		\end{equation}
		sends any integer solution of \eqref{x3px2py2pxyzp1} to an integer solution of the equation
		\begin{equation}\label{x3pxpy2pxyzp1}
			x^3+x+y^2+xyz+1=0.
		\end{equation}
		For instance, the solution $(-2,-3,-1)$ to \eqref{x3px2py2pxyzp1} is mapped to $(-5,-3,8)$, which satisfies \eqref{x3pxpy2pxyzp1}.
		
		At first sight, this merely shifts us to a different equation. But repeating the same analysis for \eqref{x3pxpy2pxyzp1} yields the desired recursion.  
		
		First, we have the Vieta jumping operation
		\begin{equation}\label{x3pxpy2pxyzp1Vieta}
			(x,y,z) \longmapsto (x,-xz-y,z) = \left(x,\frac{x^3+x+1}{y},z\right),
		\end{equation}
		which again preserves integer solutions. For example, $(-5,-3,8)$ maps to $(-5,43,8)$.  
		
		Second, from \eqref{x3pxpy2pxyzp1} we obtain that $(x,y)$ are coprime and satisfy
		\[
		x^3+x+1 \equiv 0 \pmod{y}, 
		\qquad
		y^2+1 \equiv 0 \pmod{x}.
		\]
		Setting $X=(y^2+1)/x$ gives
		\[
		0 \equiv X^3(x^3+x+1)=(y^2+1)^3+(y^2+1)X^2+X^3 \equiv X^3+X^2+1 \pmod{y}.
		\]
		Hence
		\[
		X^3+X^2+1 \equiv 0 \pmod{y}, 
		\qquad
		y^2+1 \equiv 0 \pmod{X}.
		\]
		This implies that $X^3+X^2+y^2+1$ is divisible by $Xy$, and
		\[
		Z=-\frac{X^3+X^2+y^2+1}{Xy}
		= -\frac{x^3+x(y^2+1)+(y^2+1)^2}{x^2y}
		\]
		is an integer. Therefore the transformation
		\begin{equation}\label{eq:trans4}
			(x,y,z) \longmapsto \left(\frac{y^2+1}{x},\, y,\,
			-\frac{x^3+x(y^2+1)+(y^2+1)^2}{x^2y}\right)
		\end{equation}
		maps solutions of \eqref{x3pxpy2pxyzp1} back to solutions of the original equation \eqref{x3px2py2pxyzp1}.  
		For example, $(-5,43,8)$ is sent to $(-370,43,-3175)$.
		
		In summary, starting from any integer solution of \eqref{x3px2py2pxyzp1}, one can apply in sequence the four transformations
		\[
		\eqref{x3px2py2pxyzp1Vieta}, \quad \eqref{eq:trans2}, \quad
		\eqref{x3pxpy2pxyzp1Vieta}, \quad \eqref{eq:trans4},
		\]
		and obtain an integer solution of the same equation. 
		Repetition of this cycle may produce new solutions to both \eqref{x3px2py2pxyzp1} and \eqref{x3pxpy2pxyzp1}, provided that the process does not go along a cycle.  
		Note that simply iterating \eqref{eq:trans2} and \eqref{eq:trans4} would be useless, since they are inverses of each other.
	\end{detail}
	
	We may now solve Problem \ref{prob:3varcub} for equation \eqref{x3px2py2p9xyzp1}.
	
	\begin{example}\label{ex:x3px2py2p9xyzp1} 
		Equation \eqref{x3px2py2p9xyzp1} has a solution 
		\begin{equation}\label{eq:x3px2py2p9xyzp1sol}
			\begin{aligned}
				x &= -19578556686240310295378317903565, \\
				y &= -101658411567714319887, \\
				z &= 418962851513108789978912616277180591709694.
			\end{aligned}
		\end{equation}
	\end{example}
	\begin{detail}
		It is sufficient to find a solution of \eqref{x3px2py2pxyzp1} with $z$ divisible by $9$. The strategy is to start from a known solution, apply the four-step recursion from the detail of Example \ref{prop:x3px2py2pxyzp1} once, and check divisibility of the resulting $z$. If $z$ is not divisible by $9$, we try a different starting solution.  
		
		A simple computer program shows that this works with the solution $(x,y,z)=(-3965,-43077,354)$ of \eqref{x3px2py2pxyzp1}. Applying the four-step recursion to this solution, we obtain a solution of \eqref{x3px2py2pxyzp1} in which $z$ is divisible by $9$. Dividing $z$ by $9$ then yields the solution \eqref{eq:x3px2py2p9xyzp1sol} to equation \eqref{x3px2py2p9xyzp1}.
	\end{detail}
	
	We do not claim that \eqref{eq:x3px2py2p9xyzp1sol} has the smallest $\max\{|x|,|y|,|z|\}$ among the integer solutions to \eqref{x3px2py2p9xyzp1}, but clearly any solution of comparable size would be entirely inaccessible to find by direct search.

	\section{The $n$-step procedure.}\label{sec:nstep}
	
	\subsection*{Equations of the form $P(x) + Q(y) + xyz = 0$.}
	
	After solving equations \eqref{eq:shortestopenbook} and \eqref{x3px2py2p9xyzp1}, the next-shortest unresolved cases of Problem~\ref{prob:3varcub} reported in \cite{MR4823864} were
	\begin{equation}\label{y2p10xyzpx3mxm2}
		x^3 - x + y^2 + 10xyz - 2 = 0,
	\end{equation}
	and
	\begin{equation}\label{y2p7xyzp3x3m2}
		y^2 + 7xyz + 3x^3 - 2 = 0.
	\end{equation}
	We focus on equation \eqref{y2p7xyzp3x3m2}. Equation \eqref{y2p10xyzpx3mxm2} is similar and is left to the reader as Exercise \ref{ex:y2p10xyzpx3mxm2}. 
	
	Clearly, finding an integer solution of \eqref{y2p7xyzp3x3m2} is equivalent to finding a solution of
	\begin{equation}\label{y2pxyzp3x3m2}
		y^2 + xyz + 3x^3 - 2 = 0,
	\end{equation}
	with $z$ divisible by $7$. Thus our strategy is to develop a method for producing integer solutions to \eqref{y2pxyzp3x3m2}, and then produce one with $z \equiv 0 \pmod{7}$.
	
	Equation \eqref{y2pxyzp3x3m2} resembles those studied in the previous section, such as \eqref{x3px2py2pxyzp1} and \eqref{x3pxpy2pxyzp1}. However, the coefficient $3$ of $x^3$ prevents us from directly reusing the four-step recursion of Section~\ref{sec:4step}. A deeper analysis is therefore required.
	
	Equation \eqref{y2pxyzp3x3m2} belongs to the general family
	\begin{equation}\label{PxpQypxyz}
		P(x) + Q(y) + xyz = 0,
	\end{equation}
	where $P,Q \in \mathbb{Z}[t]$.  
	Mordell~\cite{MR51852} and Schinzel~\cite{MR3320468} developed a method for proving that many such equations admit infinitely many integer solutions.  
	We start by illustrating this approach with examples somewhat simpler than \eqref{y2pxyzp3x3m2}.
	
	\subsection*{Negative Pell equations of special form.}
	
	Open Question~5.71 of \cite{MR4823864} asks whether the negative Pell’s equation
	\begin{equation}\label{eq:negPell}
		x^2 - dy^2 = -1,
	\end{equation}
	admits integer solutions for infinitely many $d$ of the form $d = z^2 + 8$.  
	As shown in \cite{MR4823864}, this is equivalent to asking whether there are infinitely many $z$ such that
	\begin{equation}\label{2x2mxyzmy2m1}
		2x^2 - xyz - y^2 - 1 = 0
	\end{equation}
	has integer solutions $(x,y)$. The following proposition gives a positive answer. 
	
	\begin{proposition}\label{prop:2x2mxyzmy2m1}
		Equation \eqref{2x2mxyzmy2m1} is solvable for all $z$ of the form $z=1-(-2)^n$, for $n=1,2,3,\dots$.
	\end{proposition}
	\begin{proof}
		Equation \eqref{2x2mxyzmy2m1} is the case $k=-1$ of the family
		\begin{equation}\label{2x2mxyzmy2pk}
			2x^2 - xyz - y^2 + k = 0.
		\end{equation}
		
		If $k$ is even, then one checks directly that the transformation
		\begin{equation}\label{2x2mxyzmy2pmk2trans}
			(x,y,z) \longmapsto \left(\frac{x^2+k/2}{y},\,x,\,z\right)
		\end{equation}
		maps integer solutions $(x,y,z)$ of \eqref{2x2mxyzmy2pk} satisfying $y\neq 0$ and $y\mid(x^2+k/2)$ to integer solutions of
		\[
		2x^2 - xyz - y^2 - k/2 = 0.
		\]
		Indeed, a straightforward algebraic calculation shows
		\[
		2\left(\frac{x^2+k/2}{y}\right)^2 - \left(\frac{x^2+k/2}{y}\right) x z - x^2 - k/2
		= \frac{(k+2x^2)(2x^2 - xyz - y^2 + k)}{2y^2} = 0,
		\]
		where the last equality follows from \eqref{2x2mxyzmy2pk}.  
		Thus, if $k$ is divisible by $2^m$, the process can be iterated $m$ times, dividing $k$ by $-2$ at each step, provided that the conditions $y\neq0$ and $y\mid(x^2+k/2)$ are satisfied at all steps. Notice, however, that for $k\neq0$, this procedure produces solutions to a chain of distinct equations with progressively smaller $|k|$, never returning to the original one.
		
		Nevertheless, this suffices for Open Question~5.71. Indeed, for any $n\geq 1$, direct substitution shows that
		\[
		(x,y,z)=(1,1,\,1-(-2)^n)
		\]
		is a solution to \eqref{2x2mxyzmy2pk} with $k=-(-2)^n$. Let us apply the transformation \eqref{2x2mxyzmy2pmk2trans} $n$ times starting from this solution. If at any step $x$ and $y$ are odd, then
		\[
		2(x^2+k/2)=y(xz+y)
		\]
		implies $y\mid(x^2+k/2)$. If also $4\mid k$, the quotient is odd. Starting with $x=y=1$, the first $n-1$ steps therefore preserve oddness of both coordinates. Every denominator is thus odd and nonzero, and the last step, with $k=2$, is integral as well. Hence, applying the transformation \eqref{2x2mxyzmy2pmk2trans} $n$ times yields a solution of \eqref{2x2mxyzmy2m1} with the same $z$. Thus \eqref{2x2mxyzmy2m1} is solvable for all $z=1-(-2)^n$, $n=1,2,3,\dots$.
	\end{proof}
	
	Similarly, Open Question~5.76 of \cite{MR4823864} asks whether \eqref{eq:negPell} is solvable for infinitely many $d=z^2-8$. This reduces to asking whether
	\begin{equation}\label{2x2mxyzpy2p1}
		2x^2 - xyz + y^2 + 1 = 0
	\end{equation}
	has integer solutions $(x,y)$ for infinitely many values of $z$.   
	
	\begin{proposition}
		Equation \eqref{2x2mxyzpy2p1} is solvable for all $z$ of the form $z=2^n+3$, for $n=1,2,3,\dots$.
	\end{proposition}
	\begin{proof}
		Equation \eqref{2x2mxyzpy2p1} is the case $k=1$ of the family
		\begin{equation}\label{2x2mxyzpy2pk}
			2x^2 - xyz + y^2 + k = 0.
		\end{equation}
		If $k$ is even, then \eqref{2x2mxyzmy2pmk2trans} maps solutions of \eqref{2x2mxyzpy2pk} with $y\neq 0$ and $y\mid(x^2+k/2)$ to solutions of
		\[
		2x^2 - xyz + y^2 + k/2 = 0.
		\]
		Moreover, for any $n\geq 1$, substitution shows that
		\[
		(x,y,z) = (1,1,\,2^n+3)
		\]
		is a solution of \eqref{2x2mxyzpy2pk} with $k=2^n$. Iterating the transformation \eqref{2x2mxyzmy2pmk2trans} $n$ times then produces a solution of \eqref{2x2mxyzpy2p1} with the same $z$. Here $2(x^2+k/2)=y(xz-y)$, so the same parity and divisibility induction as in the proof of Proposition \ref{prop:2x2mxyzmy2m1} proves that all $n$ steps produce integral triples $(x,y,z)$, with both $x$ and $y$ being odd after the  first $n-1$ steps. Thus \eqref{2x2mxyzpy2p1} is solvable in integers $(x,y)$ for all $z=2^n+3$, $n=1,2,3,\dots$.
	\end{proof}
	
	\subsection*{An example with cubic $P(x)$.}
	
	Equations \eqref{2x2mxyzmy2m1} and \eqref{2x2mxyzpy2p1} involve quadratic $P,Q$.  
	As a next step, consider the equation
	\begin{equation}\label{y2pxyzpx3p2}
		y^2 + xyz + x^3 + 2 = 0,
	\end{equation}
	posed in Open Question~5.50 of \cite{MR4823864}.  
	
	\begin{proposition}
		Equation \eqref{y2pxyzpx3p2} has infinitely many integer solutions.
	\end{proposition}
	\begin{proof}
		The statement of the proposition follows from Schinzel ~\cite[Corollary 2]{MR3320468} discussed below, but we include the proof to illustrate the method.
		
		A simple congruence argument modulo $4$ shows that $x$ and $y$ must both be odd, and then \eqref{y2pxyzpx3p2} implies that $x$ and $y$ are coprime.  
		Let $x_1=x$, $x_2=y$. Then \eqref{y2pxyzpx3p2} implies
		\[
		x_1^3+2 \equiv 0 \pmod{x_2},
		\qquad
		x_2^2+2 \equiv 0 \pmod{x_1}.
		\]
		Setting $x_3 = \tfrac{x_2^2+2}{x_1}$, one checks that $x_3$ is odd and coprime to $x_2$. Modulo $x_2$,
		\[
		0 \equiv x_3^3(x_1^3+2) = (x_2^2+2)^3 + 2x_3^3 \equiv 2(4+x_3^3).
		\]
		Since $x_2$ is odd, this implies
		\[
		x_3^3+4 \equiv 0 \pmod{x_2},
		\qquad
		x_2^2+2 \equiv 0 \pmod{x_3}.
		\]
		Defining $x_4=\tfrac{x_3^3+4}{x_2}$ yields another odd integer coprime to $x_3$, and modulo $x_3$,
		\[
		0 \equiv x_4^2(x_2^2+2) = (x_3^3+4)^2+2x_4^2 \equiv 2(8+x_4^2).
		\]
		Thus
		\[
		x_3^3+4 \equiv 0 \pmod{x_4},
		\qquad
		x_4^2+8 \equiv 0 \pmod{x_3}.
		\]
		
		Iterating this construction $n-1$ times produces a system
		\[
		x_{2n-1}^3 + A_n \equiv 0 \pmod{x_{2n}}, 
		\qquad
		x_{2n}^2 + B_n \equiv 0 \pmod{x_{2n-1}},
		\]
		where integers $A_n,B_n$ are defined by recursion
		\[
		A_1=B_1=2,\qquad A_{j+1}=\frac{B_j^3}{A_j},\qquad
		B_{j+1}=\frac{A_{j+1}^2}{B_j}=\frac{B_j^5}{A_j^2}.
		\]
		These are powers of $2$ with positive exponents: writing $A_j=2^{a_j}$, $B_j=2^{b_j}$, the recurrence $(a_j,b_j)\mapsto(3b_j-a_j,5b_j-2a_j)$ preserves $1\leq a_j\leq b_j$. Choosing, for instance, $x_{2n-1}=x_{2n}=1$ and solving backwards determines $x_1,x_2$, hence $(x,y)$, as a solution of \eqref{y2pxyzpx3p2}. It remains to justify that this solution is integral. 
		
		Indeed, suppose $U=x_{2j+1}$ and $V=x_{2j+2}$ are positive, odd and coprime, with
		\[
		V\mid U^3+A_{j+1},\qquad U\mid V^2+B_{j+1}.
		\]
		Set $v=(U^3+A_{j+1})/V$ and $u=(v^2+B_j)/U$. The first quotient is an odd integer and $\gcd(U,v)=1$, since any common divisor divides $A_{j+1}$, a power of $2$. Moreover,
		\[
		V^2(v^2+B_j)\equiv A_{j+1}^2-B_jB_{j+1}=0\pmod U.
		\]
		Coprimality of $U,V$ therefore makes $u$ an odd integer. Also $\gcd(u,v)=1$, since a common divisor divides $B_j$. Finally,
		\[
		U^3(u^3+A_j)\equiv B_j^3+A_jU^3
		=A_j(A_{j+1}+U^3)\equiv0\pmod v.
		\]
		Cancelling $U^3$ gives $v\mid u^3+A_j$, while $u\mid v^2+B_j$ by definition. Thus $(u,v)=(x_{2j-1},x_{2j})$ remains positive, odd and coprime. Because the process starts with $(1,1)$, this proves, by induction, that $(x_{2j-1},x_{2j})$ are positive, odd and coprime for all $j=n,n-1,\dots, 1$. For $j=1$, coprimality gives $x_1x_2\mid x_1^3+x_2^2+2$, so the corresponding $z$ is integral. 
		
		For example, for $n=2$, we have $x_3=x_4=1$, hence $x_2=\tfrac{x_3^3+4}{x_4}=5$, and $x_1 = \tfrac{x_2^2+2}{x_3}=27$. Direct verification shows that $(x,y)=(27,5)$ is indeed an integer solution to \eqref{y2pxyzpx3p2}, with $z=-\frac{y^2+x^3+2}{xy}=-146$.  

		We can obtain an integer solution to \eqref{y2pxyzpx3p2} for each $n\geq 1$ in this way. It is easy to see that this set contains infinitely many distinct integer solutions. 
		Indeed, at each backward step, if $U\geq V\geq1$, then
		\[
		v=\frac{U^3+A_{j+1}}V>U,\qquad
		u=\frac{v^2+B_j}U>v.
		\]
		Starting with terminal pair $(1,1)$ therefore gives a strictly decreasing sequence of positive odd coordinates when read forwards through $x_{2n-1}=1$. In particular, $x_1\geq4n-3$. Thus the set of constructed solutions is unbounded as $n$ increases. 
	\end{proof}
	
	\subsection*{Application to equation \eqref{y2p7xyzp3x3m2}.}
	
	We next apply the described method to find an integer solution to equation \eqref{y2p7xyzp3x3m2}.
	
	\begin{example}\label{ex:y2p7xyzp3x3m2} 
		Equation \eqref{y2p7xyzp3x3m2} has a solution 
		\begin{equation}\label{eq:y2p7xyzp3x3m2sol}
			\begin{aligned}
				x &= 47699434725285831080938680589289, \\
				y &= 80298610335148427555, \\
				z &= -12143437727264755796194424115079504569776282.
			\end{aligned}
		\end{equation}
	\end{example}
	\begin{detail}
		To find a solution of \eqref{y2p7xyzp3x3m2}, it suffices to generate a solution of \eqref{y2pxyzp3x3m2} with $z\equiv 0 \pmod{7}$. Only the first few steps of the recursion are needed for this.  
		
		Assume $(x,y,z)$ solves \eqref{y2pxyzp3x3m2} with $y$ odd. Then
		\[
		y^2-2 \equiv 0 \pmod{x}, 
		\qquad
		3x^3-2 \equiv 0 \pmod{y}.
		\]
		Set $X=(y^2-2)/x$. Then $X$ is odd, and modulo $y$,
		\[
		0 \equiv X^3(3x^3-2)=3(y^2-2)^3-2X^3 \equiv -24-2X^3.
		\]
		Hence
		\[
		y^2-2 \equiv 0 \pmod{X}, 
		\qquad
		X^3+12 \equiv 0 \pmod{y}.
		\]
		Setting $Y=(X^3+12)/y$, another odd integer, we find modulo $X$,
		\[
		0 \equiv Y^2(y^2-2) = (X^3+12)^2 - 2Y^2 \equiv 144 - 2Y^2.
		\]
		Thus
		\[
		Y^2-72 \equiv 0 \pmod{X}, 
		\qquad
		X^3+12 \equiv 0 \pmod{Y}.
		\]
		
		Now we may search for odd integers $Y=1,3,5,\dots$, then for (positive and negative) divisors $X$ of $Y^2-72$, and check whether $Y\mid (X^3+12)$. If so, recover
		\[
		y = \tfrac{X^3+12}{Y}, \qquad
		x = \tfrac{y^2-2}{X}, \qquad
		z_0=-\tfrac{y^2+3x^3-2}{xy}.
		\]
		We retain the candidate only if $X\mid(y^2-2)$ and $z_0$ is an integer. Then $(x,y,z_0)$ is a solution of \eqref{y2pxyzp3x3m2}. If $z_0\equiv 0 \pmod{7}$, then $(x,y,z_0/7)$ is a solution of \eqref{y2p7xyzp3x3m2}.  
		This succeeds already for $Y=30761$, with divisor $X=135177007$ of $Y^2-72$ yielding solution \eqref{eq:y2p7xyzp3x3m2sol}.
	\end{detail}
	
	\subsection*{General results.}
	
	While the main focus of this work is on cubic equations, we remark that the general family \eqref{PxpQypxyz} contains equations of all degrees. 
	Schinzel~\cite{MR3320468} applied the described method to prove that many equations of the form \eqref{PxpQypxyz} admit infinitely many integer solutions.  
	In particular, \cite[Corollary 2]{MR3320468} states that this holds for all equations of the type
	\begin{equation}\label{eq:axnpbympxyzpc}
		ax^n + by^m + xyz + c = 0,
	\end{equation}
	with nonzero integers $a,b,c$ and positive integers $m,n$ satisfying $(n-1)(m-1)>1$. It seems that the work \cite{MR3320468} is not as well known as it deserves to be. For example, it is left as an open question in \cite{MR4823864} whether equations \eqref{y2pxyzpx3p2}, $y^2 + xyz + x^3 - 3 = 0$, $y^2 + xyz + x^3 + 4 = 0$ and $y^2 + xyz + 2x^3 + 1 = 0$ have infinitely many integer solutions. All these equations are of the form \eqref{eq:axnpbympxyzpc}, and the positive answer follows immediately from \cite[Corollary 2]{MR3320468}. 
	
	More recently, Koll{\'a}r and Li~\cite{kollar2024mordell} proved that \eqref{PxpQypxyz} has infinitely many integer solutions whenever $P$ and $Q$ are both cubic polynomials. In addition, \cite{kollar2024mordell} provides some geometric intuition behind the Mordell-Schinzel method.

	\subsection*{Beyond family \eqref{PxpQypxyz}.}
	
	We remark that many equations, not necessarily cubic, that are originally not of the form \eqref{PxpQypxyz} can be reduced to this form, and then the described method applies. 
	
	\begin{example}
		Equation 
		\begin{equation}\label{eq:x2y2px2zmz2m1}
			x^2y^2+x^2z-z^2-1=0
		\end{equation}
		has infinitely many integer solutions.
	\end{example}
	\begin{detail}
		This equation was left open in \cite[Section~8.3.1]{MR4823864}, and it is not of the form \eqref{PxpQypxyz}. However, the substitution 
		\begin{equation}\label{eq:zsubst}
			y=-v/4, \qquad z = x y + (x^2 - u)/2, 
		\end{equation} 
		for new variables $u, v$ reduces the equation to
		$$
		-x^4+u^2+xuv+4=0.
		$$
		This equation is of the form \eqref{eq:axnpbympxyzpc}, and \cite[Corollary~2]{MR3320468} implies that it has infinitely many solutions with $xu\neq0$ and $\gcd(u,4)=1$. For each such solution, $u$ is odd, reduction modulo $2$ makes $x$ odd, and reduction modulo $4$ then gives $4\mid v$. Hence, $y$ and $z$ given by \eqref{eq:zsubst} are integers, and $(x,y,z)$ is a solution to \eqref{eq:x2y2px2zmz2m1}. The original triple determines $v=-4y$ and $u=x^2+2xy-2z$, so distinct auxiliary solutions give distinct solutions of the original equation. 
	\end{detail}

	\section{Exercises and Open Questions.}\label{sec:open}
	
	We encourage readers to practice the methods described above by working through the following exercises. Note that the exercises include both cubic and quartic equations. 
	
	\begin{exercise}\label{ex1}
		Using a smart search as in Examples \ref{ex:searchcong} and \ref{ex:searchcongquad}, find an integer solution to each of the following equations: 
		\begin{equation}\label{eq:exersise1}
			-2 x + x^3 + y^2 - x y^2 - x z^2 + 3 = 0,
		\end{equation}
		\begin{equation}\label{eq:exersise2}
			-2 x + x^2 + x^3 + y + y^3 + y z^2 - 1=0,
		\end{equation}
		\begin{equation}\label{eq:exersise3}
			1-x+x^3+x^2 y^2+z+z^2 = 0,
		\end{equation}
		\begin{equation}\label{eq:found-cubic-a}
			y^2z+yz^2=x^3+x^2+3x-1,
		\end{equation}
		\begin{equation}\label{eq:found-cubic-b}
			2x^3+3xy^2+z^3+z^2+1=0,
		\end{equation}
		\begin{equation}\label{eq:found-cubic-c}
			y^2z+yz^2=3x^3+x^2+x-1,
		\end{equation}
		\begin{equation}\label{eq:found-cubic-f}
			x^2y+xy^2+xz^2+2x^2-z^2+3=0.
		\end{equation}
	\end{exercise}

	\begin{exercise}\label{ex:found-integers}
		Use the method of Example \ref{ex:x3y3z3pxyzp5} to find an integer solution to each of the following equations:
		\begin{equation}\label{eq:found-cubic-d}
			x^3+2x+y^3+2y+z^3+2z=xyz+1,
		\end{equation}
		\begin{equation}\label{eq:l15sym2}
			2(x^3+y^3+z^3)=xyz+1.
		\end{equation}
	\end{exercise}

	\begin{exercise}\label{ex2}
		Use the method of Example \ref{ex:Pell3var} to find an integer solution to each of the following equations:
		\begin{equation}\label{eq:exersise4}
			3x+x^2z^2+2y^2z+1=0,
		\end{equation} 
		\begin{equation}\label{eq:exersise5}
			3x^2y+y^2z^2+2z-1=0.
		\end{equation}
	\end{exercise}

	\begin{exercise}\label{ex3}
		Use the method of Example \ref{ex:param2} to prove that equation
		\begin{equation}\label{eq:exersise6}
			z^2+y^2z+x^3+x-1=0
		\end{equation} 
		has infinitely many integer solutions.
%
%
	\end{exercise}

	\begin{exercise}\label{ex3a}
		Use the method of Example \ref{ex:x3py2pxyzm2} to prove that equations
		\begin{equation}\label{eq:exersise6a}
			y^2+x^2y+z^2x+1=0,
		\end{equation} 
		\begin{equation}\label{eq:exersise6b}
			y^2+x^2y+z^2x+2=0,
		\end{equation} 
		\begin{equation}\label{eq:exersise6c}
			z^2-xy^2-x^3+2=0,
		\end{equation}
		\begin{equation}\label{eq:go-pell-family}
			y^2+x^2y+xz^2-2=0
		\end{equation}
		are solvable in integers $(y,z)$ for infinitely many integers $x$.
	\end{exercise}
	
	\begin{exercise}\label{ex4}
		Use Proposition \ref{prop:y2pz2mxdm1} to prove that the equation
		\begin{equation}\label{eq:exersise7}
			y^2+2x^3y+z^2+1=0
		\end{equation} 
		has infinitely many integer solutions.
	\end{exercise}

	\begin{exercise}\label{ex:y2p10xyzpx3mxm2}
		Use the method of Example \ref{ex:y2p7xyzp3x3m2} to find an integer solution to equation \eqref{y2p10xyzpx3mxm2}.
	\end{exercise}
	
	\begin{exercise}\label{ex5}
		Using the method of Section \ref{sec:nstep}, construct, for each of the following equations, an infinite family of integer solutions. Use this to produce a solution with $\min\{|x|,|y|,|z|\}>10^{10}$.
		\begin{equation}\label{eq:exersise10}
			y^2 + xyz + x^3 - x - 2 = 0,
		\end{equation}
		\begin{equation}\label{eq:exersise11}
			y^2 + xyz + y + x^3 + 2 = 0.
		\end{equation}
	\end{exercise}
	
	We now turn to a discussion of several open problems. As mentioned in \cite[Section 8.3.2]{MR4823864}, the shortest cubic equations with open Problem \ref{prob:3varcub} were equations \eqref{eq:shortestopenbook}, \eqref{y2p10xyzpx3mxm2}, \eqref{y2p7xyzp3x3m2}, and
	\begin{equation}\label{7x3p2y3m3z2m1}
		7x^3+2y^3=3z^2+1.
	\end{equation}
	The first three equations have integer solutions, see Examples \ref{ex:searchcong} and \ref{ex:y2p7xyzp3x3m2} and Exercise \ref{ex:y2p10xyzpx3mxm2}, while equation \eqref{7x3p2y3m3z2m1} has no integer solutions \cite{grechuk2026shortest}. The shortest cubic equations for which Problem \ref{prob:3varcub} remains open are listed in Table \ref{tab:cubshortest}; both have length $l=12+\log_2 3\approx13.6$. Heuristic arguments suggest that these equations may have large solutions, and readers of all levels are invited to try to find them using either an optimized search or an ingenious direct construction.
	
	\begin{table}[!ht]
	
		\begin{center}
			\begin{tabular}{ |c|c| }
				\hline
				Equation & Equation \\
				\hline\hline
				$(3x-1)y^2+xz^2=x^3-2$ & $y^2z+yz^2=6x^3+x^2+1$ \\
				\hline
			\end{tabular}
			\caption{\label{tab:cubshortest} The shortest cubic equations for which Problem \ref{prob:3varcub} remains open.}
		\end{center}
	
	\end{table}
	
	In Section~\ref{sec:optdir}, we also considered the variant of Problem~\ref{prob:3varcub} restricted to symmetric equations. The shortest unsolved instance is
	\begin{equation}\label{eq:l15sym}
		x^3 + x + y^3 + y + z^3 + z = xyz + 1,
	\end{equation}
	of length $l=15$. The next-shortest open symmetric equation is \eqref{eq:x3y3z3} with $k=114$, whose length is $9+\log_2 114\approx15.83$; see \cite[Section~7]{grechuk2024systematic}.
	
%
	
	The shortest cubic equations for which Problem \ref{prob:3varcubinf} remains open are equations of the form
	\[
	z^2 + y^2 z + P(x) = 0,
	\quad\quad 
	P(x) \in \{x^3 - 2,\; x^3 - x - 1\},
	\]
	together with the equation
	\[
	x^2y + y^2z + z^2x = 1.
	\]
	All these equations have length $l = 9$. For each of them, it is conjectured that the solution set is infinite \cite[Section~8.3.1]{MR4823864}. 
	
	For a broader collection of related open questions, see \cite{grechuk2024systematic}.
	
	\paragraph{Acknowledgements.} We are grateful to the referees for their valuable comments and
	suggestions, which helped to improve the quality of the paper.
	
	\paragraph{DISCLOSURE STATEMENT.} No funding was received for this study. The author has no relevant financial or non-financial competing interests to report. 
	
	\paragraph{Declaration of generative AI use.} All uses of large language models in obtaining solutions to equations
	reported in this paper are acknowledged explicitly alongside the corresponding solutions. ChatGPT was also used for minor language polishing of the final text and to assist with checking the manuscript and references.

	\bibliography{href} 
	\bibliographystyle{vancouver}
	
	\appendix
	\section{Solutions to exercises.}
	
	We provide full solutions to Exercises \ref{ex3}, \ref{ex3a} and \ref{ex4}. For other exercises, only the answers are given.
	
	\subsection{Answers to Exercise \ref{ex1}.}
	$$
	(x,y,z) = (-63017373,57059718,26746548) \quad \text{solves} \,\, \eqref{eq:exersise1}
	$$
	$$
	(x,y,z) = (-115648481, 393149, 1983495873) \quad \text{solves} \,\, \eqref{eq:exersise2}
	$$
	$$
	(x,y,z) = (-1398651019, 153, 52307072551909) \quad \text{solves} \,\, \eqref{eq:exersise3}
	$$ 
	$$
	(x,y,z) = (16852584801875,20167801990609,-28496089784237) \quad \text{solves} \,\, \eqref{eq:found-cubic-a}
	$$
	$$
	(x,y,z) = (-15985616853,84362449981,70438064692) \quad \text{solves} \,\, \eqref{eq:found-cubic-b}
	$$
	$$
	(x,y,z) = (-783954692511,1797526169071,-838276125548) \quad \text{solves} \,\, \eqref{eq:found-cubic-c}
	$$
	$$
	(x,y,z) = (-2450412151997178,92792217037094,467727250324161) \quad \text{solves} \,\, \eqref{eq:found-cubic-f}
	$$
	The solutions to \eqref{eq:exersise1} and \eqref{eq:exersise2} were found by ChatGPT~5.4. The solution to \eqref{eq:exersise3} was found by Eugene Go with the help of ChatGPT~5.4 and reported on MathOverflow\footnote{\url{https://mathoverflow.net/a/509415}}, where the equation is written after the change $x\mapsto -x$.
	The solutions to \eqref{eq:found-cubic-a}--\eqref{eq:found-cubic-c} were found by Avi Eisenberg using Claude Opus~5.5. The solution to \eqref{eq:found-cubic-f} was found by Jamal Agbanwa using Claude Opus~5.5.

	\subsection{Answers to Exercise \ref{ex:found-integers}.}
	\[
	(x,y,z) = (723809206820,-631758385864,-245500254229) \quad \text{solves} \,\, \eqref{eq:found-cubic-d}
	\]
	\[
	(x,y,z) = (784464819555,-706181253695,-335317485833) \quad \text{solves} \,\, \eqref{eq:l15sym2}
	\]
 The solutions to \eqref{eq:found-cubic-d} and \eqref{eq:l15sym2} were found by Avi Eisenberg using Claude Opus~5.5. 
 The solution to \eqref{eq:l15sym2} was independently reported by the MathOverflow user \texttt{ike}, who used Claude Opus~5.5 to write search code\footnote{\url{https://mathoverflow.net/a/515637}}.

	\subsection{Answers to Exercise \ref{ex2}.}
	$$
		(x,y,z) = (-47103378393904407,262260511590478592,-62) \quad \text{solves} \,\, \eqref{eq:exersise4}
	$$
	$$
		(x,y,z) =  (26598666324717134136290869, -141, 3879814237310199004275254) \quad \text{solves} \,\, \eqref{eq:exersise5}
	$$
	
	\subsection{Solution to Exercise \ref{ex3}.}
	
	Equation \eqref{eq:exersise6} is quadratic in $z$, so $(y^2)^2-4(x^3+x-1)$ must be a perfect square, say $t^2$, so $t^2=y^4-4x^3-4x+4$. Similar to Example \ref{ex:param2}, we can try to find substitutions $y=Y(s)$ and $x=X(s)$ to get $t^2=As^3+Bs^2=s^2(As+B)$, or alternatively rewrite the equation as $y^4=t^2+4x^3+4x-4$ and try to find substitutions $t=T(s)$ and $x=X(s)$ to get $y^4=As^5+Bs^4=s^4(As+B)$. For this equation, substitutions $x=4s-9s^2$ and $t=2-4s+5s^2-54s^3$, found by the method of undetermined coefficients, reduce the equation to $y^4=s^4(3348 s - 1271)$. Since $155^4\equiv-1271\pmod{3348}$, for any integer $u\geq0$ we may take
	\[
	q=3348u+155,\qquad s=\frac{q^4+1271}{3348},\qquad
	y=sq,\qquad z=\frac{t-y^2}{2}.
	\]
	Then $s$ is integral and $3348s-1271=q^4$. Also $q$ is odd, so $t\equiv s^2\equiv y^2\pmod2$, proving that $z$ is integral. Finally, $|x|=|4s-9s^2|$ is unbounded as $u\to\infty$. This shows that the equation has infinitely many integer solutions.
%
%
%

	\subsection{Solution to Exercise \ref{ex3a}.}

	For every pair of integers $(u,v)$ satisfying $v^2=2u^2+2u-3$, the triple
	\[
	x=2u^2+2u+1,\qquad y=-(2u^4+2u^3+u^2-2u-1),\qquad z=(u^2+u+1)v,
	\]
	solves \eqref{eq:exersise6a}. This parametrization was found by ChatGPT~5.6 Sol Ultra and previously posted on MathOverflow\footnote{\url{https://mathoverflow.net/a/513173}}.
	
	For every pair of integers $(a,b)$ satisfying $a^2-2b^2=1$, the triple
	\[
	x=-2a^2,\qquad y=2(a-1)a^4+2b,\qquad z=2ba^3+1,
	\]
	solves \eqref{eq:exersise6b}.
	
	For every pair of integers $(u,y)$ satisfying $3y^2=1404u^2+520u+75$, the triple
	\[
	(x,y,z)=\bigl(81u^2+30u+3,\ y,\ (27u+5)(27u^2+10u+2)\bigr)
	\]
	solves \eqref{eq:exersise6c}.
	
We verify the conditions of Gauss' theorem for the three auxiliary equations, written respectively as $v^2-2u^2-2u+3=0$, $a^2-2b^2-1=0$, and $3y^2-1404u^2-520u-75=0$. They have integer solutions $(u,v)=(2,3)$, $(a,b)=(3,2)$, and $(u,y)=(0,5)$, respectively. Their discriminants are $D=8$, $8$, and $16848=36^2\cdot13$, and the corresponding values of $\Delta$ are $-28$, $8$, and $452400$. Thus Gauss' theorem gives infinitely many integer solutions to each auxiliary equation. Fixing $u$, $a$, or $u$, respectively, leaves at most two values of the other variable, so in each case the parameter defining $x$ is unbounded. Consequently, the resulting values of $x$ are unbounded.

	For \eqref{eq:go-pell-family}, start with $(p,q)=(1,6)$ and repeatedly replace $(p,q)$ by $(q,6q-p)$. These pairs satisfy $p^2-6pq+q^2=1$ and have unbounded positive $p$ and $q$. Set
	\[
	B=8p^3q,\qquad x=2-B^2,\qquad T=1-2p^2x,\qquad
	y=BT,\qquad z=(q-p)T-2p.
	\]
	Direct calculation yields
	\[
	y^2+x^2y+xz^2-2=xT^2(p^2-6pq+q^2-1)=0.
	\]
	Thus these formulas give integer solutions with unbounded $|x|$. The family was found by Eugene Go using ChatGPT~5.6 Sol Ultra.

	\subsection{Solution to Exercise \ref{ex4}.}
	
	Completing the square in \eqref{eq:exersise7} gives $(y+x^3)^2+z^2=x^6-1$. Thus it suffices to find infinitely many solutions of $t^2+z^2=x^6-1$ and set $y=t-x^3$. As we know from Example \ref{ex:y2pz2mx3m1}, for $x_0=203$, both $x_0^3-1$ and $x_0^3+1$ are the sums of two squares, hence their product $x_0^6-1$ is also the sum of two squares. Explicitly, $203^6-1 = 433218^2 + 8354202^2$. Also, $203^6+1 = (203^3)^2+1^2$. Proposition~\ref{prop:y2pz2mxdm1}, with $d=6$ and $x_0=203$, now gives solutions for every $x=203^{2^n}$, $n\geq0$, and hence infinitely many distinct triples. 
	
	\subsection{Answer to Exercise \ref{ex:y2p10xyzpx3mxm2}.}
	$$
	\begin{aligned}
		x &= 23499130751021842, \\
		y &= 252697047241468990409432149765008357514, \\
		z &= -1075346360334969622883.
	\end{aligned}
	$$
	This solution was first reported by Dmitry Ezhov on MathOverflow\footnote{\url{https://mathoverflow.net/q/466803/}}.
	
	\subsection{Answer to Exercise \ref{ex5}.}
	
	For the equation \eqref{eq:exersise10}, define $(x_1,y_1,z_1)=(1,1,1)$. If $n\geq 2$, then define $F_2(t):=t^3-t^2+4$, $B_2:=-8$. Then, for each $2\le k\le n-1$, if $F_k(t)=t^3+a_kt^2+b_kt+c_k$, define $a_{k+1}:=\frac{b_kB_k}{c_k}$, $b_{k+1}:=\frac{a_kB_k^2}{c_k}$, $c_{k+1}:=\frac{B_k^3}{c_k}$, $B_{k+1}:=\frac{B_k^5}{c_k^2}$. Next define $X_n=Y_n=1$, and then, backwards for $k=n-1,\dots,2$, $Y_k:=\frac{F_{k+1}(X_{k+1})}{Y_{k+1}}$, $X_k:=\frac{Y_k^2+B_k}{X_{k+1}}$. Finally, set $y_n=\frac{F_2(X_2)}{Y_2}$, $x_n=\frac{y_n^2-2}{X_2}$ and $z_n=-\frac{x_n^2+X_2-1}{y_n}$. Then $(x_n,y_n,z_n)$ is an integer solution to \eqref{eq:exersise10}. For example, for $n=3$,
	$$
	\begin{aligned}
		x_3 &= 174500277797793982, \\
		y_3 &= -59724033508, \\
		z_3 &= 509850811523445830900783.
	\end{aligned}
	$$
	
	For the equation \eqref{eq:exersise11}, define $(x_1,y_1,z_1)=(1,1,-5)$. If $n\geq 2$, then define $(A_1,D_1,B_1):=(2,1,2)$, and then, for each $1\le k\le n-1$, $A_{k+1}:=\frac{B_k^3}{A_k}$, $D_{k+1}:=\frac{D_kB_k^2}{A_k}$ and $B_{k+1}:=\frac{B_k^5}{A_k^2}$. Next define $X_n=Y_n=1$, and then, backwards for $k=n-1,\dots,1$, $Y_k:=\frac{X_{k+1}^3+A_{k+1}}{Y_{k+1}}$ and $X_k:=\frac{Y_k^2+D_kY_k+B_k}{X_{k+1}}$. Finally, define $x_n:=X_1$, $y_n:=Y_1$, and $ z_n:=-\frac{x_n^2+X_2}{y_n}$. Then $(x_n,y_n,z_n)$ is an integer solution to \eqref{eq:exersise11}. For example, for $n=3$,
	$$
	\begin{aligned}
		x_3 &= 83014382679461342, \\
		y_3 &= 37463637943, \\
		z_3 &= -183948706266517082961897.
	\end{aligned}
	$$
	
\end{document}